\documentclass[a4paper, 10pt]{amsart}

\usepackage{amsmath,amssymb,hyperref}
\hypersetup{hidelinks}

\newtheorem{theorem}{Theorem}[section]
\newtheorem{lemma}[theorem]{Lemma}
\newtheorem{proposition}[theorem]{Proposition}

\theoremstyle{remark}
\newtheorem{remark}[theorem]{Remark}

\numberwithin{equation}{section}

\newcommand{\T}{\mathbb T}
\newcommand{\Z}{\mathbb Z}
\newcommand{\one}{\mathbf 1}

\newcommand{\E}{\mathbb E}
\newcommand{\Prob}{\mathbb P}
\newcommand{\R}{\mathbb R}

\title{Power bounds for sum-free subsets of sets of integers}
\author{Dongchun Han and Qinghai Zhong}
\address{School of Mathematics, Southwest Jiaotong University, Chengdu 610031, China}
\email{han-qingfeng@163.com}
\address{Institute of Mathematics and Interdisciplinary Sciences, Xidian University,\newline Xi'an 710126, China}
\email{zhong@xidian.edu.cn}

\newcommand{\e}{\mathrm e}
\newcommand{\prm}{\mathcal P}
\newcommand{\D}{\mathcal D}
\newcommand{\cJ}{\mathcal J}
\newcommand{\norm}[1]{\lVert #1\rVert}
\begin{document}
\begin{abstract}
Let $\mathsf S(N)$ be the largest integer $k$ such that every set of
$N$ positive integers contains a sum-free subset of size $k$.
Erd\H{o}s proved that $\mathsf S(N)\ge N/3$, and Eberhard, Green,
and Manners showed that
$\mathsf S(N)=N/3+o(N)$. We prove that there exist absolute constants
$0<c_1<c_2<1$ such that
 $N^{c_1}\le\mathsf S(N)-N/3\le N^{c_2}$
for all sufficiently large $N$.
For the lower bound, we combine Fourier analysis with double counting.
For the upper bound, we prove a stability theorem for sets with few
Schur triples and use hypergraph containers in a probabilistic construction.
\end{abstract}
\maketitle

\section{Introduction}

A set of integers is \emph{sum-free} if it contains no solution of
$x+y=z$, where $x$ and $y$ need not be distinct. For a finite set
$A$ of positive integers, let $\alpha(A)$ denote the largest size of
a sum-free subset of $A$. For each positive integer $N$, let
\[
 \mathsf S(N)=\min\{\alpha(A):A\subseteq\mathbb N,\ |A|=N\}.
\]

In 1965, Erd\H{o}s \cite{Erdos} proved that $\mathsf S(N)\ge N/3$.
Can a larger constant replace $1/3$ for all $N$? His example
$\{2,3,4,5,6,8,10\}$ bounds any such constant by $3/7$.
Alon and Kleitman \cite{ak} lowered this bound to $12/29$ in 1990
and Lewko \cite{lew} to $11/28$ in 2010. In 2014, Eberhard, Green,
and Manners \cite{egm} proved that $\mathsf S(N)=N/3+o(N)$.
Eberhard \cite{fol} later deduced the same asymptotic formula from
multiplicative F{\o}lner sequences.

Diananda and Yap \cite{dy} and Green and Ruzsa \cite{gr} studied
sum-free sets in finite abelian groups. Jing and Wu \cite{jw,jw2}
studied $(k,\ell)$-sum-free subsets, which avoid solutions of
$x_1+\cdots+x_k=y_1+\cdots+y_\ell$ for fixed $k>\ell\ge1$.

How large is the excess $\mathsf S(N)-N/3$? Alon and Kleitman
\cite{ak} proved that it is at least $1/3$. In 1997, Bourgain
\cite{bou} raised this bound to $2/3$ for $N\ge3$ (see also \cite{sha}).
In 2025, Bedert \cite{bed} proved that the excess tends to infinity
by showing that $\mathsf S(N)-N/3\gg\log\log N$. In 2026, Han and
Zhong \cite{han} improved this to $\mathsf S(N)-N/3\gg\sqrt{\log N}$. Hokanson
\cite{hok} subsequently announced a lower bound of $\exp((\log N)^a)$
for every fixed $0<a<1/5$.

In the other direction, Zhang \cite{zhang} constructed, for every
sufficiently large $N$, an $N$-element set $A\subseteq\{1,\ldots,N^2\}$
with $\alpha(A)-N/3\ll N/\log N$.

We obtain power bounds in both directions.

\begin{theorem}\label{t1}
There exist absolute constants $0<c_1<c_2<1$ such that
\[
 N^{c_1}\le\mathsf S(N)-N/3\le N^{c_2}
\]
for every sufficiently large positive integer $N$.
\end{theorem}

\begin{remark}\label{r1}
In fact, the proof of Theorem~\ref{t1} shows that
$N^{1/10000}\le\mathsf S(N)-N/3\ll N^{64/65}$.
An AI-assisted refinement of our methods yields $c_1=1/117$ and
$c_2=5/8$ at the cost of a substantially longer proof.
Further refinements may improve the exponents but seem unlikely to determine the exact order of
$\mathsf S(N)-N/3$. We shall limit updates of the longer manuscript
to recording improvements by others. It is available at \url{https://addcombin.github.io/sum-free.pdf}.
\end{remark}

After the preliminaries in Section~\ref{p}, we prove the lower bound
in Section~\ref{sec:count}. For a counterexample $A$ with $\max A$
minimal, we bound $\max A$ using the Fourier expansion of the indicator
of $[1/3,2/3)$ as in \cite{bou,bed}, Chang's theorem \cite{san}, and
simultaneous approximation \cite{cus}. We then derive incompatible
bounds for the same count of points on lines, using
Proposition~\ref{prop:count} and averaging over rational shifts
with prime denominators. For background on the Littlewood problem,
lacunary series, and rectification, see \cite{kon,mps}, \cite{rud},
and \cite{blr}, respectively.

For the upper bound we construct an $N$-element subset of
$\{1,\ldots,\lceil N^{6/5}\rceil\}$ in which every sum-free subset
has size at most $N/3+O(N^{64/65})$. In Section~\ref{g}, Kneser's
inequality \cite{Kneser} and the equality cases of the Riesz--Sobolev
inequality characterized by Christ and Iliopoulou \cite{ci} lead to a stability result for sets with few
Schur triples (Proposition~\ref{l18}).

In Section~\ref{sec:measure}, for $J=N^{1/65}$ we construct a random
positive integer $Y$ with $\Prob(Y\theta\in[1/3,2/3))\le1/3+O(J^{-1})$
uniformly in $\theta\in\R/\Z$. From its law we construct a probability measure
$\mu$ on the ambient interval. The hypergraph container method of
Balogh, Morris, and Samotij \cite{bms} and Saxton and Thomason \cite{ST} covers all sum-free subsets of this interval by a family $\mathcal C$ with
$\log|\mathcal C|=o(N/J^2)$. Section~\ref{g}, Lemma~\ref{l2}, and
the arithmetic removal lemma \cite{green,fox} imply
$\mu(C)\le1/3+O(J^{-1})$ for each container $C$. We then sample
according to $\mu$.

\section{Preliminaries}\label{p}

We generally follow Tao and Vu \cite{tv}, with $\mathbb N=\{1,2,\ldots\}$.
For $K\ge0$ and $x\in\R$, write $[K]=\{1,\ldots,\lfloor K\rfloor\}$,
$x_+=\max\{x,0\}$, and $\{x\}=x-\lfloor x\rfloor$. Write $\one_A$
for the indicator of $A$ and $m\cdot A=\{ma:a\in A\}$ for $m\in\mathbb N$.
The letter $p$ denotes a prime. We use standard asymptotic notation
and natural logarithms unless otherwise specified.

For a finite set $B\subseteq\mathbb N$, let $r_{B\pm B}(z)$ count
the ordered pairs $(x,y)\in B^2$ with $x\pm y=z$. The number of
ordered Schur triples in $B$ is
\[
 T_3(B)=\sum_{z\in B}r_{B+B}(z)=\sum_{z\in B}r_{B-B}(z).
\]

Let $\T=\R/\Z$. We write $\e(t)=\exp(2\pi\mathrm i t)$ and
$\|t\|=\min_{n\in\Z}|t-n|$ for $t\in\R$. Unless otherwise specified,
integrals are over $\T$ with respect to normalized Haar measure,
and $\sum_n$ denotes summation over $n\in\Z$.

On a compact abelian group $G$ with Haar probability measure $m_G$,
we write $\norm{f}_r$ for the $L^r(G,m_G)$ norm. For $f,g\in L^1(G)$
and a character (continuous homomorphism) $\gamma:G\to\T$, set
\[
 \widehat f(\gamma)=\int_G f(x)\e(-\gamma(x))\,dm_G(x)
 \quad\text{and}\quad
 (f*g)(x)=\int_G f(y)g(x-y)\,dm_G(y).
\]
The latter is defined for almost every $x$. On $\T$ and $\Z/M\Z$
we identify $n\in\Z$ and $r\in\Z/M\Z$ with the characters $t\mapsto nt$
and $x\mapsto rx/M\bmod 1$, respectively.

Let $\chi$ be the nonprincipal Dirichlet character modulo $3$.
Set $I=[1/3,2/3)\subset\T$ and $g=\one_I-1/3$. For $\xi\ge0$, let
$I_\xi=\{t\in\T:\|t\|\ge1/3-\xi\}$.
In particular, $I_0=I\cup\{2/3\}$.

\begin{lemma}\label{l02}
For $d\in\mathbb N$ and $t\in\T$, we have
$\sum_{h=0}^{d-1}g(t+h/d)=\chi(d)g(dt)$.
Moreover, for every nonzero $n\in\Z$, we have
$\widehat g(n)=-\frac{\sqrt3}{2\pi}\frac{\chi(n)}n$.
\end{lemma}
\begin{proof}
Integrating $\e(-nt)$ over $I$ proves the second identity.
Since $\widehat g(0)=0$ and $\chi$ is completely multiplicative,
both sides of the first identity have Fourier coefficient
$d\widehat g(dn)=\chi(d)\widehat g(n)$ at each frequency $dn$
and zero elsewhere. Fourier uniqueness \cite{rag} and right-continuity imply equality everywhere.
\end{proof}

Since $I$ is sum-free in $\T$, we have $\sum_{a\in A}\one_I(at)\le\alpha(A)$
for every finite $A\subseteq\mathbb N$ and $t\in\T$.

\begin{lemma}\label{grid}
Let $K,d\in\mathbb N$ and let $\theta=a/d+\beta$, where $a\in\Z$,
$\gcd(a,d)=1$, and $\beta\in\R$. Then
\[
 \frac1K\sum_{n=1}^K g(n\theta)
 =\frac{\chi(d)}d\int_0^1 g(dK\beta t)\,dt+O(d/K+d|\beta|).
\]
\end{lemma}
\begin{proof}
For each integer $0\le j<d$, the congruence $an\equiv j\pmod d$ selects
one residue class of $n$ modulo $d$. On this class,
$g(n\theta)=g(j/d+n\beta)$. The function $t\mapsto g(j/d+K\beta t)$
is constant on each of $O(1+K|\beta|)$ intervals partitioning $[0,1]$.
In the chosen residue class the points $n/K$ are spaced $d/K$ apart.
Counting them in each interval with error at most two yields
\[
 \sum_{\substack{n\in[K]\text{ with }an\equiv j\,(\mathrm{mod}\,d)}} g(n\theta)
 =\frac Kd\int_0^1 g(j/d+K\beta t)\,dt+O(1+K|\beta|).
\]
We sum over $j$, apply the first identity in Lemma~\ref{l02},
and divide by $K$.
\end{proof}

By the prime number theorem for arithmetic progressions
\cite[Chapter~11]{mv}, there are $\sim x/(2\log x)$ primes
$p\in(x,2x]$ with $\chi(p)=-1$. Partial summation and Mertens'
product theorem \cite[Section~2.2]{mv} yield, respectively,
\begin{equation}\label{primes}
 \sum_{\substack{p\le x\text{ with }\chi(p)=-1}}\frac{\log p}{p}
 \sim\tfrac12\log x
 \quad\text{and}\quad
 \prod_{p\le x}(1+1/p)\le2\log x
\end{equation}
for sufficiently large $x$. For the product we use
$1+1/p\le(1-1/p)^{-1}$ and $e^\gamma<2$, where $\gamma$ is Euler's constant.

\section{The lower bound}\label{sec:count}

Let $N,P\in\mathbb N$, $m=N/P$, and let $\prm$ be a nonempty set
of primes in $(P,2P]$. For finite $Y\subseteq\Z$, label the entry
in row $x\in Y$ and column $(p,y)\in\prm\times Y$ by $(p,t)$,
where $t=p(y-x)$.

Fix $\Delta\subseteq\Z$ and mark a selection of entries, each with $t\in\Delta$.
Within each row, draw a directed edge $(p,t)\to(r,t')$ between marked
entries if and only if $t'-t\in\Delta$, allowing loops.

Set $D_P=[-2P,2P]\cap\Z$. For $r\in\prm$ and
$\boldsymbol d=(d_1,d_2,d_3)\in D_P^3$, let $\ell_r(\boldsymbol d)$
be the largest number of points of $Y^4$ in a translate of
$\Z(r,\boldsymbol d):=\{n(r,d_1,d_2,d_3):n\in\Z\}$.

\begin{proposition}\label{prop:count}
Suppose $R$ is sufficiently large, $P\ge R^{12}$, $|Y|\le3N$,
and for all $r\in\prm$ and $b\in\Z$ we have
\begin{equation}\label{spread}
 |\Delta\cap(b+r\Z)|\le Rm.
\end{equation}
If at least $N^2/R$ entries are marked and, for every $L\in\mathbb N$,
any $L$ marks in one row induce at least $L^2/R$ edges, then
\begin{equation}\label{lines}
 \mathcal L:=\max_{r\in\prm}\sum_{\boldsymbol d\in D_P^3}
 \ell_r(\boldsymbol d)\gg\frac{m\sqrt P}{R^{15}}.
\end{equation}
\end{proposition}
\begin{proof}
If $M$ marks are distributed among the rows with $M_x$ in row $x$,
they induce at least $\sum_x M_x^2/R\ge M^2/(3RN)$ edges by
Cauchy--Schwarz \cite[Chapter~3]{ra}. Colour each edge $(p,t)\to(r,t')$ by the pair consisting of $r$
and the rank of $t'-t$ in the increasing enumeration of
$\Delta\cap(-t+r\Z)$. Since $r\mid t'$,
the colour and the initial vertex determine the edge. By \eqref{spread},
at most $PRm=RN$ colours occur among at least $N^3/(3R^3)$ edges.
Fix a most frequent colour and retain the initial vertices of its
edges. This leaves at least $N^2/(3R^4)$ marks.

Let $r$ be the prime in this colour. If column $(p,y)$ is retained
in rows $x$ and $x+rn$, then $t$ changes by $-prn$. Thus
$\Delta\cap(-t+r\Z)$ and the rank of $t'-t$ are unchanged.
The difference is therefore fixed, so the terminal column changes
from $(r,v)$ to $(r,v+(r-p)n)$. For three fixed columns $(p_i,y_i)$,
possibly repeated, the points $(x,v_1,v_2,v_3)$ thus lie in one translate
of $\Z(r,r-p_1,r-p_2,r-p_3)$ per residue class of $x$ modulo $r$.
Hence at most $r\,\ell_r(r-p_1,r-p_2,r-p_3)$ rows retain all three.

The retained marks induce $\gg N^3/R^9$ edges of all colours combined.
By \eqref{spread}, at most $Rm$ marks per row have a given prime.
Since $P\ge R^{12}$, at most $3NP(Rm)^2=o(N^3/R^9)$ edges have equal primes.
Let $\mathcal E$ consist of the remaining edges
$(p_1,t_1)\to(p_2,t_2)$.

For $\eta\in\mathcal E$, set $L_\eta=\ell_{p_1}(p_2,p_2,p_2)$ and let $M_\eta$
count the edges of $\mathcal E$ in the same row with the same difference
$(p_2-p_1,t_2-t_1)$. By H\"older's inequality \cite[Chapter~3]{ra},
\[
 |\mathcal E|^3\le
 \left(\sum_\eta 1/M_\eta\right)\left(\sum_\eta L_\eta\right)
 \left(\sum_\eta M_\eta/L_\eta\right).
\]
The first factor counts distinct triples $(x,p_2-p_1,t_2-t_1)$, hence is
$O(RN^2P)$ since $|\Delta|\le2PRm$ by \eqref{spread}.
Each row contributes at most $(Rm)^2$ edges per prime pair.
Summing first over $p_2$ bounds the second factor by $3NP(Rm)^2\mathcal L$.

The third factor counts ordered pairs of edges in a common row $x$ with weight
$1/L_\eta$ for the first edge $\eta$. Number their columns $(p_i,y_i)$
in order. Since $t_i=p_i(y_i-x)$, equal differences mean that
\[
 p_2-p_1=p_4-p_3\quad\text{and}\quad
 p_2y_2-p_1y_1=p_4y_4-p_3y_3.
\]
Fix $p_1,p_2,p_3,y_3,y_4$. Then $p_4$ is determined, and
$\gcd(p_1,p_2)=1$ forces the points $(y_2,y_1,y_1,y_1)$ to lie in
one translate of $\Z(p_1,p_2,p_2,p_2)$. Thus there are at most $L_\eta$
choices for $(y_1,y_2)$, cancelling the weight. Applying the row
bound to the first three columns yields
\[
 \sum_\eta M_\eta/L_\eta\le9N^2r
 \sum_{p_1,p_2,p_3\in\prm}\ell_r(r-p_1,r-p_2,r-p_3)
 \le18N^2P\mathcal L.
\]
Combining the three bounds yields
$N^9/R^{27}\ll|\mathcal E|^3\ll R^3N^7P\mathcal L^2$,
which proves \eqref{lines}.
\end{proof}

\begin{proof}[\bfseries Proof of the lower bound in Theorem~\ref{t1}]

Set $c_1=1/10000$, $K=N^{1/3000}$, and $R=K^{11}$.
Fix a sufficiently large $N$ and suppose that some $N$-element set
$A\subseteq\mathbb N$ satisfies $\alpha(A)-N/3<N^{c_1}=K^{3/10}$.
Choose such an $A$ with $M=\max A$ minimal.

To bound $M$, set $X=\{0\}\cup A\cup(-A)$ and define
\[
 B(t)=\sum_{x\in X}\e(xt)\quad\text{and}\quad
 F(t)=1+\frac{2\pi}{\sqrt3}\left(\alpha(A)-\sum_{a\in A}\one_I(at)\right).
\]
Since $I$ is sum-free, $F\ge1$. By hypothesis, $\int F\ll K^{3/10}$.
For $n\ne0$, Lemma~\ref{l02} yields
\[
 \widehat F(n)=\sum_{j\ge1}\frac{\chi(j)}j\one_{j\cdot X}(n).
\]
Let $\mathrm{Id}$ denote the identity operator and set $(\mathcal T_p f)(t)=f(pt)$.
Since $\chi$ is completely multiplicative,
$\mathrm{Id}-\chi(p)\mathcal T_p/p$ cancels the terms with $p\mid j$.
Applying these operators for $p\le N^4$ to $F-\int F$ leaves $B-1$
and terms with $j>N^4$. By Parseval's identity \cite{rag} for each $x\in X\setminus\{0\}$
and the triangle inequality, the latter have combined $L^2$ norm at most
$2N(\sum_{j>N^4}j^{-2})^{1/2}\le2/N$.
Each operator has $L^1$ norm at most $1+1/p$, so \eqref{primes} and
$\norm{F-\int F}_1\le2\int F$ imply
\begin{equation}\label{bnorm}
 1\le L:=\norm{B}_1\ll K^{3/10}\log N=o(K^{1/3}).
\end{equation}

Since $\widehat B=\one_X$ and $\norm{B}_2=\sqrt{2N+1}$, Chang's
theorem \cite{san} with $\varepsilon=1/L$ yields $\Lambda\subseteq\Z$
with $k=|\Lambda|\ll L^2\log N$ such that every $a\in A$ is a
signed sum of distinct elements of $\Lambda$.

Suppose $M\ge2(8k)^k$. By Dirichlet's simultaneous approximation theorem \cite[p.~219]{cus},
some integer $1\le u\le(8k)^k\le M/2$ satisfies $\|u\lambda/M\|\le1/(8k)$
for all $\lambda\in\Lambda$. Thus $\|ua/M\|\le k/(8k)=1/8$ for $a\in A$.
Round $(1-u/M)a$ to the nearest integer $a'$. Before rounding,
all gaps, including that from zero, are at least $1/2$, so
$A'=\{a':a\in A\}$ has $N$ positive elements.
If $x+y=z$ in $A$, then $|x'+y'-z'|\le3/8$, so $x'+y'=z'$.
Hence $\alpha(A')\le\alpha(A)$ and $\max A'=M-u<M$, contrary to
minimality. Thus $M<2(8k)^k$. By \eqref{bnorm},
\[
 \log M\ll L^2(\log N)^2\ll K^{3/5}(\log N)^4=o(K^{2/3}).
\]

Set $P=\lceil K^{400}\rceil$, $m=N/P$, and $D=4PM$, so $P\ge R^{12}$
and $P^7=o(N)$. A nonzero integer $n$ has at most $\log|n|/\log P$
prime divisors in $(P,2P]$. Let $p$ be uniform on any set of at
least $P/(4\log P)$ primes in this interval. Then for every integer
$n$ with $0<|n|\le D$ we have
\begin{equation}\label{div}
 P\Prob(n\equiv0\pmod p)\le4\log|n|\le4K^{2/3}.
\end{equation}
There are at least $P/(3\log P)$ primes in $(P,2P]$ with $\chi(p)=-1$.
For these primes the average of $m_p:=|X\cap p\Z|$ is at most
$1+8K^{2/3}m$ by \eqref{div}. Hence at least $P/(4\log P)$ of them
satisfy $m_p\le1+32K^{2/3}m$. Denote their set by $\prm$.

To majorize $\one_X$, set
\[
 V=\prod_{\substack{p\le D\\ \chi(p)=-1}}(\mathrm{Id}+\mathcal T_p/p)F,\qquad
 v=\widehat V,\quad\text{and}\quad w(n)=2(1-|n|/D)_+v(n).
\]
Then $V\ge1$ and $v(0)\ll K^{3/10}\log D=o(K)$ by \eqref{primes}
and the bound on $M$. Let $\cJ$ consist of those $j\in[D]$ whose
prime factors are all congruent to $1$ modulo $3$. For every integer
$n$ with $0<|n|\le D$, cancellation yields
\begin{equation}\label{weight}
 v(n)=\sum_{j\in\cJ}\frac{\one_{j\cdot X}(n)}j.
\end{equation}
The coefficients sum to $\sum_{j\in\cJ}1/j\le1+\log D\le K^{2/3}$.
Since $1\in\cJ$, $v(0)\ge1$, and $D\ge2M$, we have $w\ge\one_X$. The polynomial
$W(t)=\sum_n w(n)\e(nt)$ is the convolution of $V$ with
$2D^{-1}|\sum_{k=1}^D\e(kt)|^2$, so $W\ge0$. For $b\in\Z$, $r\in\mathbb N$,
and $\theta\in\T$, we average $W((\theta+h)/r)\e(-b(\theta+h)/r)$ over $h\bmod r$
and apply the triangle inequality to obtain
\begin{equation}\label{move}
 \left|\sum_n w(b+rn)\e(n\theta)\right|\le\sum_n w(rn)\e(n\theta).
\end{equation}
For $r\in\prm$, each $j\in\cJ$ is coprime to $r$, so
$|(j\cdot X)\cap r\Z|=m_r$. Taking $\theta=0$ yields
\begin{equation}\label{zero}
 |X\cap(b+r\Z)|\le\sum_n w(b+rn)\le\sum_n w(rn)
 \le2K+2K^{2/3}m_r\le100K^{4/3}m.
\end{equation}

Set $V_1=V$ and obtain $V_p$ by omitting the factor
$\mathrm{Id}+\mathcal T_p/p$ for $p\in\prm$. For $b\in\{1\}\cup\prm$,
$V(t)\ge V_b(bt)/b$. Since $F$ is even almost everywhere,
$\widehat V_b$ is real. On $X$, $v\ge1$ and
$\norm{V-V_p}_1\le K/p$ imply $\widehat V_b\ge1/2$.
For $x_1,\ldots,x_s\in X$, set $Z(t)=\sum_i\e(x_it)$. By Cauchy--Schwarz \cite[Chapter~3]{ra},
\begin{equation}\label{pairs}
 \sum_{i,k}v(b(x_i-x_k))=\int_\T V(t)|Z(bt)|^2\,dt
 \ge\frac{|\int V_b Z|^2}{b\int V_b}\ge\frac{s^2}{4bK}.
\end{equation}

We verify the marking hypotheses of Proposition~\ref{prop:count}
for every $Y\subseteq X$ with $|Y|\ge N/K^4$. Increasing the coefficient
of $\one_X$ in \eqref{weight} until the coefficients sum to $K$
produces a majorant of $v$ on $[-D,D]$, including at zero.
Since $|p(y-x)|\le4PM=D$ for $x,y\in Y$, summing \eqref{pairs}
with $b=p$ over $\prm$ and dividing by the total weight $K$ shows
that for some $j\in\cJ$ at least
\[
 \frac{|\prm||Y|^2}{8PK^2}\ge\frac{N^2}{32K^{10}\log P}
 \ge\frac{N^2}R
\]
entries satisfy $p(y-x)\in j\cdot X$. Mark these entries and set
$\Delta=j\cdot\{n\in\Z:w(n)\ge1/(8K)\}$. Then $j\cdot X\subseteq\Delta$.
Since $\gcd(j,r)=1$ for $r\in\prm$, \eqref{zero} bounds each residue
class in $\Delta$ modulo $r$ by $800K^{7/3}m\le Rm$, proving \eqref{spread}.

For $s$ marks in one row write $t_i=jx_i$ with $x_i\in X$. Apply
\eqref{pairs} with $b=1$. Since $|x_i-x_k|\le2M\le D/2$,
$\sum_{i,k}w(x_i-x_k)\ge s^2/(4K)$. Pairs that are not edges
contribute at most $s^2/(8K)$ in total. Since $W\ge0$, each edge contributes at most
$\int W=w(0)\le2K$, so there are at least $s^2/(16K^2)\ge s^2/R$ edges.

It remains to choose $Y$ so that the line count contradicts
\eqref{lines}.
For $p\in\prm$, sum $\sum_{a\in A}\one_I(at)\le\alpha(A)$ over
$t=h/p$ with $1\le h<p$. By Lemma~\ref{l02}, the $N-(m_p-1)/2$
elements of $A$ coprime to $p$ each contribute $(p+1)/3$. Hence
\[
 (N-(m_p-1)/2)(p+1)\le(N+3K^{1/3})(p-1).
\]
Thus $pm_p\ge4N-O(N/p+pK^{1/3})\ge |X|+N$.
For $p$ uniform on $\prm$, set
\[
 \D f(t)=\E_p\sum_{h=1}^{p-1}f(t+h/p),\qquad
 B_1=\D B,\quad\text{and}\quad \Sigma=\int B\,B_1=\E_p(pm_p-|X|)\ge N.
\]
The Fourier multiplier $u_n=\E_p(p\one_{\{p\mid n\}}-1)$ of $\D$
satisfies $-1\le u_n\ll K^{2/3}$ on $X\setminus\{0\}$ by \eqref{div}.
Since $\sum_{x\in X}u_x=\Sigma$, Parseval's identity \cite{rag} implies
\[
 \norm{B_1}_2^2\ll P^2+K^{2/3}\sum_{x\in X}(2+u_x)\ll K^{2/3}\Sigma.
\]
H\"older's inequality \cite[Chapter~3]{ra} with exponents $5/2,5/2,5$ yields
\[
 \Sigma^5\le\norm{B}_1^2\norm{B_1}_2^4\int |B|^3|B_1|
 \le\norm{B}_1^3\norm{B_1}_2^4\norm{\D(|B|^3)}_\infty,
\]
since $\D$ is self-adjoint and $|B_1|\le\D|B|$. Thus \eqref{bnorm} and
the bound on $\norm{B_1}_2$ imply $\D(|B|^3)(t)\gg N^3/K^{7/3}$ for some $t$.
For each $p$ choose $1\le h_p<p$ maximizing $|B(t+h_p/p)|$ and set
$\varepsilon_p=\operatorname{sgn} B(t+h_p/p)$.
By orthogonality and \eqref{zero},
\[
 \sum_{h\bmod p}|B(t+h/p)|^2
 \le p|X|\max_b|X\cap(b+p\Z)|\ll K^{4/3}N^2.
\]
Bounding one factor in each cubic term by $|B(t+h_p/p)|$ and
setting $G(n)=\E_p\varepsilon_p\e(nh_p/p)$, we obtain
\[
 \sum_{x\in X}|G(x)|\ge\sum_{x\in X}\e(xt)G(x)
 =\E_p|B(t+h_p/p)|\gg N/K^{11/3}.
\]
Since $|G|\le1$, the set $Y=\{x\in X:|G(x)|\ge K^{-4}\}$ has
at least $N/K^4$ elements.

Fix $r\in\prm$ and $\boldsymbol d\in D_P^3$. Choose a translate by
$(b_0,b_1,b_2,b_3)$ attaining $\ell_r(\boldsymbol d)$.
On $Y$ we have $w\ge1$ and $|G|\ge K^{-4}$. Expanding the squared
moduli and applying \eqref{move} termwise yields
\[
 K^{-24}\ell_r(\boldsymbol d)
 \le\sum_n w(b_0+rn)\prod_{i=1}^3|G(b_i+d_i n)|^2
 \le\E\sum_n w(rn)\e\left(n\sum_{i=1}^6v_i h_{p_i}/p_i\right),
\]
where $p_1,\ldots,p_6$ are independent copies of $p$ and
$(v_1,\ldots,v_6)=(d_1,-d_1,d_2,-d_2,d_3,-d_3)$.
The inner sum is nonnegative for all integer $v_i$ by \eqref{move}.
Thus in summing over $\boldsymbol d$ we may let the $v_i$ range
independently over $[-2p_i,2p_i)\cap\Z$. Each sum contributes
$4p_i\one_{\{p_i\mid n\}}$ by orthogonality. Separating $n=0$ and
using \eqref{div} and \eqref{zero}, we obtain
\[
 K^{-24}\sum_{\boldsymbol d\in D_P^3}\ell_r(\boldsymbol d)
 \le\sum_n w(rn)\big(8P\Prob(n\equiv0\pmod p)\big)^6
 \ll KP^6+K^6N/P.
\]
Since $P^7\le N$, we obtain $\mathcal L\ll K^{30}m$,
contradicting $\mathcal L\gg K^{200-165}m=K^{35}m$ by \eqref{lines}.
\end{proof}

\section{Geometric estimates}\label{g}

\begin{proposition}\label{l18}
There exist $Q_0\in\mathbb N$ and $0<\rho<10^{-3}$ with the following
property. Let $H\in\mathbb N$ and let $B\subseteq[H]$ have size
at least $(1/3-\rho)H$. Suppose that for every $y\in B$ we have
\[
 r_{B+B}(y)+r_{B-B}(y)\le\rho H.
\]
If $B\cap[\rho H]$ contains a multiple of $Q_0$, then some
$\omega\in\T$ satisfies $\|y\omega\|>1/4$ for every $y\in B$.
\end{proposition}
\begin{proof}
Suppose the proposition fails. For each sufficiently large $j$, choose
a counterexample $B_j\subseteq[H_j]$ with $Q_0=j!$ and $\rho=1/j$. Choose $u_j\in B_j\cap[H_j/j]$ divisible
by $j!$. Then $H_j\ge j\cdot j!$. In $\Z/M_j\Z$ with $M_j=4H_j$,
set $A_j=B_j\cup(-B_j)$
and $f_j=\one_{A_j}$. Since $3H_j<M_j$, we have uniformly for $y\in B_j$
\begin{equation}\label{overlap}
 |A_j\cap(A_j-y)|=2r_{B_j-B_j}(y)+r_{B_j+B_j}(y)=o(M_j).
\end{equation}

Using normalized counting measure, order the frequencies $r_{jk}$ by
nonincreasing $|\widehat f_j(r_{jk})|$ and set $r_{jk}=0$ for $k>M_j$.
For $n$ uniform modulo $M_j$, let
\[
 X_j(n)=(n/M_j,r_{j1}n/M_j,r_{j2}n/M_j,\ldots)\in\T^{\mathbb N}.
\]
By compactness, pass to weak limits of the pushforwards under $X_j$
of normalized counting measure and its restriction to $A_j$.
For each character $\gamma$ of the product, $\E\e(\gamma(X_j(n)))$
converges and hence is eventually constant, being zero or one by
orthogonality. Thus the first limit is Haar probability $m=m_G$ on
the common kernel $G$ of the characters with limit one \cite{KN,mo}.
Every limit of points $X_j(n_j)$ lies in $G$. The second limit is
dominated by $m$, hence equals $f\,dm$ with $0\le f\le1$ Borel.
By symmetry and \eqref{overlap},
\[
 0=\lim_j\sum_r|\widehat f_j(r)|^2\widehat f_j(r)=\int_G(f*f)f\,dm.
\]
Indeed, the first $k$ coefficients converge to those of $f$ at the
corresponding coordinate characters, still orthogonal in the limit.
All other coefficients have modulus at most $k^{-1/2}$ by Parseval's
identity \cite{rag} and the ordering. This bound passes to $f$ since
every other character extends to the product \cite{mo} and eventually
avoids these $k$ frequencies under pullback. Both cubic tails are thus
at most $k^{-1/2}$ in modulus, as the squared moduli sum to at most one.

Let $t:\T^{\mathbb N}\to\T$ project onto the first coordinate,
represented in $[-1/2,1/2)$. Set $a=1/4$, $S=\{x\in G:|t(x)|<a\}$,
and $P=\ker(t|_G)$. Since $t(X_j(n))=n/M_j$ modulo one, $t$ sends
$m$ to Haar measure on $\T$. Thus the levels $t=\pm a$ have measure zero, and
$|t(X_j(n))|\le a$ on $A_j$ implies $f=0$ almost everywhere off $S$.
Pass to a subsequence with $X_j(u_j)\to v$. For each fixed
$b\in\mathbb N$, eventually $b\mid u_j$ and $u_j=o(H_j)$, so any
limit $w$ of $X_j(u_j/b)$ lies in $P$ and satisfies $bw=v$.
Hence every finite-order character of $P$ vanishes at $v$, placing
$v$ in the identity component $K_0$ of $P$ \cite{mo}.

Suppose $y_j\in B_j$ and $X_j(y_j)\to w$. By \eqref{overlap},
$f_j(n)+f_j(n+y_j)\le1$ except at $o(M_j)$ points. Testing against
nonnegative continuous functions of $X_j(n)$ and using
$X_j(n+y_j)=X_j(n)+X_j(y_j)$ yields $f(x)+f(x+w)\le1$ almost everywhere.
For each $x\in G$, define $f_x$ on $K_0$ by $f_x(z)=f(x+z)$ and set
\[
 d(x)=\int_{K_0} f_x\,dm_{K_0}
 \quad\text{and}\quad U_x=\{f_x>0\}.
\]
Taking $w=v$ and averaging over $K_0$
yields $d\le1/2$ almost everywhere. Also
$\int_S d\,dm=\lim_j 2|B_j|/M_j\ge1/6$.

By translation invariance and Fubini's theorem \cite[Chapter~8]{ra}, the mean of
$\int_{K_0}(f_x*f_y)f_{x+y}\,dm_{K_0}$ over $(x,y)\in G^2$ is $\int_G(f*f)f\,dm=0$.
Thus for almost every pair, $\one_{U_x}*\one_{U_y}$ vanishes almost
everywhere on $U_{x+y}$.
If all three sets have positive measure, Kneser's inequality
\cite[(1.14)]{ci} yields $|U_x|+|U_y|+|U_{x+y}|\le1$, where $|\cdot|=m_{K_0}$.
If one set is null, the other two densities are at most $1/2$.
Since $d(x)\le|U_x|$, in both cases
\begin{equation}\label{e20}
 d(x)+d(y)+d(x+y)\le1.
\end{equation}
Integrate over $x,y,x+y\in S$ with weight $|t(x)|+|t(y)|+|t(x+y)|$.
The three integrals on the left coincide by the symmetries
$(x,y)\mapsto(y,x)$ and $(x,y)\mapsto(x+y,-y)$. For $s=|t(x)|$, integrating
the weight over $y\in S\cap(S-x)$ yields $s(2a-s)+a^2+(a-s)^2=2a^2$.
Hence $1/2\le3\int_S d\,dm\le m(S)=1/2$, so equality holds in
\eqref{e20} almost everywhere on this domain.

For $x,z\in S$, we have $y,x+y,y+z,x+y+z\in S$ whenever $t(y)$
is sufficiently close to $-(t(x)+t(z))/2$. For almost every pair
$x,z\in S$, Fubini's theorem \cite[Chapter~8]{ra} allows us to choose such a $y$ with
equality in \eqref{e20} for $(x,y)$, $(x+y,z)$, $(y,z)$, and
$(x,y+z)$. Consequently,
\[
 d(x)+d(y)-d(z)=d(x+y+z)=d(y)+d(z)-d(x).
\]
Thus $d$ is constant almost everywhere on $S$, necessarily $1/3$.
Since $m(S\cap(S-x))>0$ for $x\in S$, the bound
$|U_x|+|U_y|+|U_{x+y}|\le1$ and $|U_x|\ge d(x)$ force
$|U_x|=1/3$ and hence $f_x=\one_{U_x}$ up to null sets for
almost every $x\in S$.

For almost every pair with $x,y,x+y\in S$, the triple
$(U_x,U_y,K_0\setminus U_{x+y})$ is admissible since its measures
$1/3,1/3,2/3$ satisfy the non-strict triangle inequalities
\cite[Definition~1.5]{ci}. The convolution vanishes almost everywhere
on $U_{x+y}$, so its integral over the complement is $1/9$, as for
centered arcs. By \cite[Theorems~1.1 and~1.2]{ci}, the three sets
are inverse images of compatibly centered arcs under a common nonzero
character, up to null sets. The Fourier support of $\one_{U_x}$
consists of multiples of this character and contains it since
$\widehat{\one_I}(1)\ne0$. It thus generates an infinite cyclic group
by connectedness, determining the character up to sign.
For almost every $x,x'\in S$, Fubini's theorem \cite[Chapter~8]{ra}
allows a common $y$ for both pairs, since $S\cap(S-x)\cap(S-x')$
contains a neighborhood of zero. Comparing the representations of
$U_y$ yields a single character $\psi$ such that for almost every $x\in S$,
\[
 f_x=\one_I(\psi+c(x))\ \text{in }L^1(K_0)
 \quad\text{and}\quad
 \e(c(x))=\widehat f_x(\psi)/\widehat{\one_I}(1).
\]
For almost every pair with $x,y,x+y\in S$, compatibility of the
centers means $1/2-c(x)+1/2-c(y)=-c(x+y)$ modulo one.
Thus $c(x+y)=c(x)+c(y)$. Extending $\Phi=\e(c)$ by zero off $S$ yields
$\Phi*\Phi=(2a-|t|)\Phi$ almost everywhere on $S$.
Since $2a-|t|>0$ on $S$, the quotient $(\Phi*\Phi)/(2a-|t|)$
is a continuous representative of $\Phi$ on $S$ \cite{rag}.
By continuity, its modulus is one throughout $S$, and the corresponding
representative of $c$ satisfies $c(x+y)=c(x)+c(y)$ whenever $x,y,x+y\in S$.
Extend $c|_P$ to a character $\gamma$ of $\T^{\mathbb N}$ \cite{mo}.
Then $c-\gamma$ factors through $t$ as a continuous additive function
on $(-a,a)$, so $c=\gamma+\lambda t\bmod1$ for some $\lambda\in\R$.

Set $\omega_j=\gamma(X_j(1))+\lambda/M_j$. Choose $y_j\in B_j$ with
$\|y_j\omega_j\|\le1/4$ and pass to a limit $X_j(y_j)\to w\in G$.
Since $0\le t(w)\le a$, the set $S\cap(S-w)$ has positive measure.
For almost every $x$ in this set, $f_x+f_{x+w}\le1$ almost everywhere
on $K_0$ by Fubini's theorem \cite[Chapter~8]{ra}. As $\psi(K_0)=\T$, the two arcs of length
$1/3$ must have disjoint interiors. This contradicts
\[
 \|c(x+w)-c(x)\|=\|\gamma(w)+\lambda t(w)\|
 =\lim_j\|y_j\omega_j\|\le1/4.\qedhere
\]
\end{proof}

\begin{lemma}\label{l5}
Let $K\in\mathbb N$ and $L\ge0$. Suppose $F\subseteq[K]$
satisfies $r_{F+F}(u)+r_{F-F}(u)\le L$ for every $u\in F$.
For $\theta\in\T$ and $0\le\xi<1/12$, we have
\[
 |\{n\in F:n\theta\in I_\xi\}|
 \le |\{n\in[K]:n\theta\in I\}|+3\xi K+2L+2.
\]
If $F\ne\varnothing$ and $\theta$ maximizes $\min_{n\in F}\|n\theta\|$
with maximum greater than $1/4$, then
$|F|\le|\{n\in[K]:n\theta\in I\}|+2L+2$.
\end{lemma}
\begin{proof}
For the first bound, discard from $F$ all $n$ with $n\theta\notin I_\xi$.
This can only decrease the representation counts.
In either assertion the fractional parts $\{n\theta\}$ for $n\in F$
lie in $(1/4,3/4)$. Set $X=\{n\in F:\{n\theta\}<1/3\}$ and
$Y=\{n\in F:\{n\theta\}\ge2/3\}$.

Suppose both sets are nonempty. The sets $X-\min Y$ and $\min X-Y$
meet only at $\min X-\min Y$. Their $|X|+|Y|-1$ differences map
under multiplication by $\theta$ into $(1/2,2/3)$ modulo one, so
their absolute values are distinct and map into $I$. For each minimum
$u$, at most $r_{F+F}(u)+r_{F-F}(u)\le L$ elements $n\in F$ satisfy
$|n-u|\in F$. Thus at least $|X|+|Y|-1-2L$ of the absolute values
lie outside $F$, proving both bounds in this case.

Suppose one set is empty. In the second assertion, maximality forces
$b=\min_{n\in F}\|n\theta\|\ge1/3$. Otherwise both $b$ and $1-b$ must
occur among the fractional parts, since a small change in $\theta$
would increase $b$ if only one occurred. Thus it suffices to prove
the first bound, taking $\xi=0$ for the second.

Assume $M=|X|+|Y|>3K\xi+2$. Set $c=1/3$ if $X\ne\varnothing$ and
$c=2/3$ otherwise. Fix a real representative of $\theta$.
For $n\in X\cup Y$, choose $k_n\in\Z$ with
$n\theta-k_n-c$ in $[-\xi,0)$ or $[0,\xi]$, respectively.
The lattice points $(n,k_n)$ lie in a parallelogram of
area $K\xi<(M-2)/2$, so Pick's theorem \cite{pick} forces collinearity.
If the shifted line through $(n,k_n+c)$ missed the origin, the
determinants of the leftmost point with the others would be $M-1$
distinct nonzero multiples of $1/3$ of one sign. Their moduli are
at most $K\xi$ since the errors lie in the same one-sided interval,
contrary to $M-1>3K\xi$.

Thus $k_n+c=na/d$ for some reduced fraction $a/d$. Taking the largest
such $n$ yields $K|\theta-a/d|\le K\xi/M<1/3$. Since $\theta-a/d$
is negative for $c=1/3$ and nonnegative for $c=2/3$, every $n\in[K]$
with $na/d=-c$ modulo one satisfies $n\theta\in I$.

Let $u$ be the least element of $F$ with $ua/d=\pm c$ modulo one.
Adding $u$ to the elements of $F$ in its class moves them into the
opposite class in $[u,K+u]$ since $2c=-c$ modulo one. At most
$r_{F-F}(u)\le L$ overlaps occur. The two classes thus contain at most
$K/d+1+L$ elements of $F$, while the class $-c$ alone contributes at
least $K/d-1$ to the count for $I$. All remaining elements of $F$
already map into $I$.
\end{proof}

\begin{lemma}\label{l12}
Let $0<s<1/100$ and let $K\ge s^{-2}$ be an integer. Suppose $F\subseteq[K]$ satisfies
$r_{F+F}(z)+r_{F-F}(z)\le s^2K$ for every $z\in F$.
Suppose some $\omega\in\T$ satisfies $\|z\omega\|>1/4$ for all $z\in F$.
If $F\cap[s^2K]$ contains a multiple of $12$, then there exist
$\theta\in\T$, an integer $h\ge5$, and $\xi\ge0$ such that
\[
 |F|/K+\xi\le1/3+1/(3h)+O(s),
\]
and every $z\in F\cap[s^2K]$ satisfies $z\theta\in I_\xi$ and $h\nmid z$.
\end{lemma}
\begin{proof}
Choose $\theta$ maximizing $\min_{z\in F}\|z\theta\|$.
By hypothesis the maximum exceeds $1/4$.
By Dirichlet's approximation theorem \cite[p.~219]{cus}, we may write $\theta=k/h+\beta$
with $k/h$ reduced, $h\le sK$, and $|\beta|\le1/(hsK)$.
If $h\mid z$ and $z\in[s^2K]$, then $\|z\theta\|\le s$, so $z\notin F$.
Thus $h\ge5$ since every positive integer less than $5$ divides $12$.
Since $h/K+h|\beta|\le2s$, Lemmas~\ref{grid} and~\ref{l5} imply
\[
 |F|/K\le1/3+\frac{\chi(h)}h\int_0^1g(hK\beta t)\,dt+O(s)
 \le1/3+1/(3h)+O(s).
\]
Indeed, $I$ occupies at most half of any interval starting at zero
in either direction, so the integral lies in $[-1/3,1/6]$.

Choose $z\in F\cap[s^2K]$ minimizing $\|z\theta\|$, and set
$b=\|z\theta\|$ and $\xi=(1/3-b)_+$. If $\xi=0$, we are done.
Otherwise it suffices to prove $|F|/K\le b+O(s^2)$. For this estimate
we may assume $\theta$ irrational by continuity, keeping $z$ fixed,
since $\|n\theta\|>1/4$ for $n\in F$ and $\|z\theta\|<1/3$ are strict.

Choose $v=\pm z$ with $v\theta=b$ modulo one. Choose a sign for
each element of $F$ so that the resulting set $F'$ maps into
$(1/4,1/2)$ under multiplication by $\theta$. Then $F'$ and $-v-F'$
both map into $[1/2-b,1/2)$. They lie in an interval of $2K+z+1$
integers and overlap in at most $r_{F+F}(z)+2r_{F-F}(z)$ places,
by considering the signs in $x+y=-v$. Summing
\[
 \one_{[1/2-b,1/2)}(n\theta)
 =b+\{n\theta-1/2\}-\{(n+v)\theta-1/2\}
\]
over this interval cancels all but $2z$ fractional parts. Hence
$2|F|\le b(2K+z+1)+O(z+s^2K)$, as required.
\end{proof}

\section{The upper bound}\label{sec:measure}

We choose the common difference of a random arithmetic progression
in Lemma~\ref{l1} and its length in Lemma~\ref{l2}.

\begin{lemma}\label{l1}
For every sufficiently large $J$, there exists a random positive
integer $D\ll J^6$ such that for every $d\in\mathbb N$ and every
nonincreasing function $f:[0,\infty)\to[0,1]$,
\[
 \E\left[\frac{\chi(Q)}Q f(QD)\right]\ge-\frac CJ,
 \qquad\text{where}\quad Q=\frac d{\gcd(d,D)}.
\]
Here $C>0$ is an absolute constant.
\end{lemma}
\begin{proof}
Include each prime $p\le81$ with $\chi(p)=-1$ in $D$ independently
with probability $1/(p+1)$. If $p\mid d$, inclusion preserves $QD$
and multiplies $\chi(Q)/Q$ by $-p$, so averaging over this choice
makes the expectation zero. Otherwise it replaces $f(t)$ by
$(pf(t)+f(pt))/(p+1)$. Thus we may omit these primes from $D$ and $d$.

In the rest of this proof, sums and products indexed by $p$ run over
the primes $81<p\le J$ with $\chi(p)=-1$. For these primes, choose mutually independent
nonnegative integer-valued random variables $E_p,A_p$ such that
for every integer $j\ge1$ and every complex $z$ with $|z|\le1$ we have
\[
 \frac{\Prob(E_p=j)}{\Prob(E_p=0)}
 =\frac4p\left(\frac3p\right)^{j-1}
 \quad\text{and}\quad \E z^{A_p}=R(z)=\frac2{3-z}.
\]
Set $w_p=\log_Jp$, $Y'=\prod_p p^{E_p}$, and
$X'=\sum_{p\mid Y'}(E_p+A_p)w_p$. Since $\E E_p=4/p+O(p^{-2})$
and $\E A_p=1/2$, \eqref{primes} yields
\[
 \E\log_JY'=2+o(1)\quad\text{and}\quad
 \E X'\le\tfrac32\E\log_JY'\le3+o(1).
\]
Before restoring the small prime factors, define
$\Prob(D=n)=\E[\one_{\{Y'=n\}}(6-X')_+]/Z$, where
$Z=\E(6-X')_+\ge6-\E X'>1$. Then $D\le J^6$ since $Y'\le J^{X'}$.

We may assume that every prime divisor of $d$ occurs in the product
defining $Y'$. Indeed, if $3\mid d$, then $\chi(Q)=0$. If $d$ has a
prime divisor exceeding $J$, then $Q>J$ and $\chi(Q)f(QD)/Q\ge-1/J$. Removing a factor $p\equiv1\pmod3$ from $d$ amounts to
replacing $f(t)$ by $f(pt)/p$.

Set $D_0=\gcd(d,Y')$ and $W=(D_0/d)\chi(d/D_0)f(dY'/D_0)$. To bound
$\E[W(6-X')_+]/Z$ from below, we prove that for every $t\in\R$ we have
\begin{equation}\label{tilt}
 |\E[W\exp(\mathrm i tX')]|\le\E W
 \quad\text{and}\quad
 \E[WX']\le(2\log_Jd+3+o(1))\E W.
\end{equation}
Write $v_p(n)$ for the exponent of $p$ in $n$. Since $p>81$, we have
$c_d:=\prod_p(3/p)^{v_p(d)}\le d^{-3/4}$. Grouping the terms according to
$b=Y'/D_0$, we obtain
\[
 \E[W\exp(\mathrm i tX')]=c_d
 \sum_{b\ge1}\Prob(Y'=b)f(db)
 \prod_p F_{v_p(d),v_p(b)}(\exp(\mathrm i tw_p)).
\]
To compute the local factors, fix $p$ and set $a=v_p(d)$ and $j=v_p(b)$.
If $j>0$, then $E_p=a+j$ and $\Prob(E_p=a+j)=(3/p)^a\Prob(E_p=j)$,
so $F_{a,j}(z)=z^{a+j}R(z)$. If $j=0$, write $H_a=F_{a,0}$.
Then $H_0=1$. For $a\ge1$, the terms with $E_p<a$ acquire a factor
$-1/p$ relative to $a-1$, hence $-1/3$ after normalization by
$(3/p)^a\Prob(E_p=0)$. Adding the term with $E_p=a$ yields
\[
 H_a=-\tfrac13H_{a-1}+\tfrac43z^aR(z).
\]
In particular, $H_1(z)=(3z-1)/(3-z)$. For $a\ge2$, iterating once yields
\[
 H_a=\tfrac19H_{a-2}+\tfrac89 z^{a-1}H_1.
\]
Since $|H_1|=1$ on the unit circle and $H'_1(1)=2$, induction yields
$|F_{a,j}(z)|\le F_{a,j}(1)=1$ there and $F'_{a,j}(1)\le2a+3j/2$.
At $t=0$ the product formula reduces to $\E W=c_d\E f(dY')$, so the
triangle inequality proves the first bound in \eqref{tilt}.
Differentiating at zero, we obtain
\[
 \E[WX']\le c_d\E[f(dY')(2\log_Jd+\tfrac32\log_JY')]
 \le(2\log_Jd+3+o(1))\E W
\]
since $f(dY')$ and $\log_JY'$ are oppositely monotone. Finite first
moments justify differentiation.

By \eqref{tilt}, $\E[W(1-\cos(t(6-X')))]\ge0$. By scaling,
$\int_0^\infty(1-\cos(tu))t^{-2}\,dt=c|u|$ for some $0<c<\infty$.
Since $|W|\le1$ and $\E X'<\infty$, Fubini's theorem \cite[Chapter~8]{ra}
therefore yields $\E[W|6-X'|]\ge0$.
Using $2x_+=x+|x|$ and \eqref{tilt}, we obtain
\[
 2\E[W(6-X')_+]\ge6\E W-\E[WX']\ge2(4/3-\log_Jd)\E W.
\]
For $d\le J^{4/3}$ this is nonnegative. Otherwise $\E W\le d^{-3/4}$
and $d^{-3/4}\log_Jd\ll J^{-1}$, as required.
\end{proof}

\begin{lemma}\label{l2}
Let $D$ be as in Lemma~\ref{l1} and $B\ge J^{17/2}$.
Independently of $D$, choose $G$ with density proportional to $xe^{-x}$
on $[J^{-1/2},2\log J]$. If $Y$ is uniform on $D\cdot[BG]$ conditional
on $D,G$, then for every $\theta\in\T$ we have
\[
 \Prob(Y\theta\in I)\le1/3+O(J^{-1}).
\]
\end{lemma}
\begin{proof}
By Dirichlet's approximation theorem \cite[p.~219]{cus}, write $\theta=a/d+\beta$ with
$a/d$ reduced, $d\le J^7$, and $|\beta|\le1/(dJ^7)$.
The reduced denominator of $Da/d$ is $Q=d/\gcd(d,D)$. Since
$BG\ge J^8$ and $D\ll J^6$, we have $Q/(BG)+QD|\beta|\ll J^{-1}$.
Applying Lemma~\ref{grid} to $D\theta$ with $K=\lfloor BG\rfloor$ yields
\[
 \E[g(Y\theta)\mid D,G]
 =\frac{\chi(Q)}Q\int_0^1g(QD\beta BGt)\,dt+O(J^{-1}).
\]
Here replacing $\lfloor BG\rfloor$ by $BG$ in the integral costs
$O(1/(BG))$ by a change of variables.

The omitted tails of $xe^{-x}$ have mass $O(J^{-1})$. Since $g$ is
bounded, replacing $G$ by $G'$ with this full density costs $O(J^{-1})$.
For independent uniform $U$ on $[0,1]$, $Z=G'U$ has density
$\int_t^\infty e^{-x}\,dx=e^{-t}$ for $t>0$. Define $f(t)=-\E g(tZ)$ for $t\in\R$.
For $t>0$ and $r=\exp(-1/(3t))$, we have
\[
 \tfrac13-f(t)=\sum_{j\ge0}(r^{3j+1}-r^{3j+2})=\frac r{1+r+r^2}.
\]
Thus $f$ decreases from $1/3$ to $0$ on $[0,\infty)$. It is even
since $I$ and $-I$ differ only at their endpoints and $Z$ has a density.
Consequently,
\[
 \Prob(Y\theta\in I)=\tfrac13-
 \E\left[\frac{\chi(Q)}Q f(|\beta|BQD)\right]+O(J^{-1}).
\]
Lemma~\ref{l1} applied to $t\mapsto f(|\beta|Bt)$ proves the assertion.
\end{proof}

\begin{proof}[\bfseries Proof of the upper bound in Theorem~\ref{t1}]

For sufficiently large $N$, set
\[
 J=N^{1/65},\quad s=J^{-1},\quad B=NJ^{7/4},
 \quad\text{and}\quad H=\lceil N^{6/5}\rceil.
\]
We first construct a probability measure on $[H]$.
Let $Q_0$ and $\rho$ be as in Proposition~\ref{l18}.
By \cite[Theorem~1.1]{egm}, we may fix a set
$A=\{d_1,\ldots,d_r\}\subseteq\mathbb N$ with
$\alpha(A)/r<1/3+\rho$. Set $L=\max A$, $K=\lfloor H/L\rfloor$,
and $C^*=12Q_0d_1\cdots d_r$.

Let $D$ and $G$ be as in Lemma~\ref{l2}, which applies since $B\ge J^{17/2}$.
Independently of $D$ and $G$, choose $(i,W)$ uniformly from
$[r]\times[J-2]$. Set $U=W(W+1)(W+2)$. Conditional on these choices, let
$Y_0$ and $Y_1$ be uniform on $d_i\cdot[K]$ and $C^*DUd_i\cdot[BG]$, respectively.
Denote their unconditional laws by $\mu_0$ and $\mu_1$, and set
$\mu=(3\mu_0+\mu_1)/4$. Lemma~\ref{l2} at $C^*Ud_i\theta$ yields
$\Prob(Y_1\theta\in I\mid U,i)\le1/3+O(s)$ uniformly in $\theta$.
Since $D\ll J^6$ and $U\le J^3$, we have $Y_1\ll BJ^9\log J=o(s^2K)$.
Both progressions have length $\gg NJ^{5/4}$, so each atom of $\mu$
is $O(s^{5/4}/N)$.

Let $\mathcal H$ be the $3$-uniform hypergraph on $[H]$ with edges
$\{x,y,x+y\}$ for $x<y$ and $x+y\le H$. Let $E(\mathcal H)$ be its edge set.
Set $\tau=H^{-1/4}$ and $\epsilon=N^2/(4|E(\mathcal H)|)\asymp H^{-1/3}$.
The average degree is of order $H$ and each pair lies in at most two
edges, so the co-degree function satisfies
$\delta(\mathcal H,\tau)\ll(H\tau^2)^{-1}=o(\epsilon)$
by \cite[Definition~3.2]{ST}. By \cite[Corollary~3.6]{ST}, every
sum-free subset of $[H]$ lies in a member of a family $\mathcal C$
of containers, each spanning at most $N^2/4$ edges, and
\begin{equation}\label{e4}
 \log|\mathcal C|\ll H\tau\log(1/\epsilon)\log(1/\tau)
 \ll N^{9/10}(\log N)^2=o(Ns^2).
\end{equation}
Counting equal summands separately, we have $T_3(C)\le N^2/2+H\le N^2$
for every $C\in\mathcal C$.

Fix $C\in\mathcal C$. We claim that
\begin{equation}\label{e5}
 \mu(C)\le1/3+O(s).
\end{equation}
Delete all $z\in C$ with $r_{C+C}(z)+r_{C-C}(z)>N$.
There are at most $2T_3(C)/N\le2N$ such elements, of total
$\mu$-measure $O(s^{5/4})$. We retain the notation $C$ for the remaining set.

We first bound $u=\mu_0(C)$ and $v=\mu_1(C)$ by $1/3+\rho$.
Write the progressions as $md_i\cdot[K']$ with $(m,K')$ equal to
$(1,K)$ and $(C^*DU,\lfloor BG\rfloor)$, respectively. Fixing $m,K'$
leaves $i$ uniform on $[r]$ by independence.

Set $C'=\{n\in[LK']:mn\in C\}$. Since $L$ is fixed and
$T_3(C')\le T_3(C)\le N^2=o((K')^2)$, Green's removal lemma
\cite{green} makes $C'$ sum-free after $o(K')$ deletions.
Each deletion affects at most $r$ dilates $n\cdot A$, so
$|C'\cap(n\cdot A)|\le\alpha(A)$ for all but $o(K')$ values of $n$.
Thus the probability of selecting an element of $C$ is
\[
 \frac{1}{rK'}\sum_{n=1}^{K'}|C'\cap(n\cdot A)|
 \le\frac{\alpha(A)}r+o(1)<\frac13+\rho.
\]
The estimate is uniform since $K'\gg NJ^{5/4}$. Averaging over
$(m,K')$ proves the assertion for both $u$ and $v$.

Choose $k$ maximizing the size of $F=\{n\in[K]:d_kn\in C\}$ and write
$|F|/K=1/3+\sigma$. Then $u\le1/3+\sigma$. If $v=0$ or $\sigma\le-\rho$,
then $3u+v\le4/3$. Otherwise $r_{F+F}(y)+r_{F-F}(y)\le N\le s^2K$ for $y\in F$,
and every $z\in C$ with $\mu_1(\{z\})>0$ satisfies
$z/d_k\in F\cap[s^2K]$ and $12Q_0\mid z/d_k$.
Since $v>0$, $\sigma>-\rho$, and $s^2\le\rho$, we may apply
Proposition~\ref{l18} and then Lemma~\ref{l12} to $F$.
Writing the angle in the lemma as $d_k\theta$, we obtain
an integer $h\ge5$ and $\xi\ge0$ satisfying $\sigma+\xi\le1/(3h)+O(s)$
such that for every $z\in C$ with $\mu_1(\{z\})>0$ we have
\[
 z\theta\in I_\xi\quad\text{and}\quad h\nmid z/d_k.
\]
In particular, $\xi\le1/15+\rho+O(s)<1/12$ for large $N$.

If $h\mid U$, then $h\mid Y_1/d_k$, so $Y_1\notin C$. The events
$h\mid W+j$ for $j=0,1,2$ are disjoint since $h\ge5$. Each has
probability $1/h+O(s)$ and implies $h\mid U$, so
$\Prob(U\equiv0\pmod h)\ge3/h-O(s)$.
Now fix a value of $U$ with $h\nmid U$. For each progression
$b\cdot[K']$ in the construction of $\mu_1$, apply Lemma~\ref{l5}
at $b\theta$ to $\{n\in[K']:bn\in C\}$ with representation bound $N$.
All these $bn$ satisfy $bn\theta\in I_\xi$, and $N/K'\le s$.
Averaging at fixed $U$ bounds $\Prob(Y_1\in C\mid U)$ by
$\Prob(Y_1\theta\in I\mid U)+3\xi+O(s)$. Hence
\[
 v\le\tfrac13\Prob(U\not\equiv0\pmod h)+3\xi+O(s)
 \le\tfrac13-\frac1h+3\xi+O(s)
 \le\tfrac13-3\sigma+O(s).
\]
Together with $u\le1/3+\sigma$, this proves \eqref{e5} after restoring
the deleted elements.

Finally, include each $n\in[H]$ in $X$ independently with probability
$(1+s)N\mu(\{n\})<1$. For each $V\in\mathcal C\cup\{[H]\}$,
$|X\cap V|$ has variance at most $(1+s)N$. By Bernstein's inequality \cite[Chapter~2]{blm},
all counts differ from their means by at most $Ns$ except with probability
at most $2(1+|\mathcal C|)\exp(-cNs^2)=o(1)$ by \eqref{e4}, for some $c>0$.
Thus we may choose $X$ with $|X|\ge N$ and, by \eqref{e5},
$|X\cap C|\le N/3+O(Ns)$ for every $C\in\mathcal C$.
Every sum-free subset of $X$ lies in a container. Taking any $N$
elements of $X$ yields $\mathsf S(N)\le\alpha(X)\le N/3+O(N^{64/65})$,
as required for every fixed $c_2\in(64/65,1)$.
\end{proof}

\section*{Acknowledgment}
This work was supported by the National Natural Science Foundation of China (Grant No.~12571578) and by Xidian University (Grant No.~21103260003).


\begin{thebibliography}{99}
\bibitem{ak}
N. Alon and D. J. Kleitman, \emph{Sum-free subsets},
in \emph{A Tribute to Paul Erd\H{o}s}, Cambridge University Press,
Cambridge, 1990, 13--26.

\bibitem{bms}
J. Balogh, R. Morris, and W. Samotij,
\emph{Independent sets in hypergraphs},
J. Amer. Math. Soc. \textbf{28} (2015), 669--709.

\bibitem{bed}
B. Bedert, \emph{Large sum-free subsets of sets of integers via
$L^1$-estimates for trigonometric series},
Ann. of Math. (2), to appear; arXiv:2502.08624.

\bibitem{blr}
Y. F. Bilu, V. F. Lev, and I. Z. Ruzsa,
\emph{Rectification principles in additive number theory},
Discrete Comput. Geom. \textbf{19} (1998), 343--353.

\bibitem{blm}
S. Boucheron, G. Lugosi, and P. Massart,
\emph{Concentration Inequalities: A Nonasymptotic Theory of Independence},
Oxford University Press, Oxford, 2013.

\bibitem{bou}
J. Bourgain, \emph{Estimates related to sumfree subsets of sets of integers},
Israel J. Math. \textbf{97} (1997), 71--92.

\bibitem{ci}
M. Christ and M. Iliopoulou,
\emph{Inequalities of Riesz--Sobolev type for compact connected Abelian groups},
Amer. J. Math. \textbf{144} (2022), 1367--1435.

\bibitem{cus}
T. W. Cusick, \emph{Dirichlet's diophantine approximation theorem},
Bull. Austral. Math. Soc. \textbf{16} (1977), 219--224.

\bibitem{dy}
P. H. Diananda and H. P. Yap,
\emph{Maximal sum-free sets of elements of finite groups},
Proc. Japan Acad. \textbf{45} (1969), 1--5.

\bibitem{fol}
S. Eberhard, \emph{F{\o}lner sequences and sum-free sets},
Bull. Lond. Math. Soc. \textbf{47} (2015), 21--28.

\bibitem{egm}
S. Eberhard, B. Green, and F. Manners,
\emph{Sets of integers with no large sum-free subset},
Ann. of Math. (2) \textbf{180} (2014), 621--652.

\bibitem{Erdos}
P. Erd\H{o}s, \emph{Extremal problems in number theory},
in \emph{Theory of Numbers}, Proc. Sympos. Pure Math. \textbf{8},
Amer. Math. Soc., 1965, 181--189.

\bibitem{fox}
J. Fox, \emph{A new proof of the graph removal lemma},
Ann. of Math. (2) \textbf{174} (2011), 561--579.

\bibitem{green}
B. Green, \emph{A Szemer\'edi-type regularity lemma in abelian groups,
with applications}, Geom. Funct. Anal. \textbf{15} (2005), 340--376.

\bibitem{gr}
B. Green and I. Z. Ruzsa, \emph{Sum-free sets in abelian groups},
Israel J. Math. \textbf{147} (2005), 157--188.

\bibitem{han}
D. Han and Q. Zhong,
\emph{The lower bound for sum-free subsets of sets of integers},
preprint, 2026, arXiv:2611.38923.

\bibitem{hok}
S. Hokanson, \emph{Large sum-free subsets of sets of integers:
a stretched-exponential gain}, preprint, 2026,
\url{https://hexagonmath.org/2612.06361v1}.

\bibitem{jw2}
Y. Jing and S. Wu, \emph{A note on the largest sum-free sets of integers},
J. Lond. Math. Soc. (2) \textbf{109} (2024), e12819, 19 pp.

\bibitem{jw}
Y. Jing and S. Wu, \emph{The largest $(k,\ell)$-sum-free subsets},
Trans. Amer. Math. Soc. \textbf{374} (2021), 5163--5189.

\bibitem{Kneser}
M. Kneser, \emph{Summenmengen in lokalkompakten abelschen Gruppen},
Math. Z. \textbf{66} (1956), 88--110.

\bibitem{kon}
S. V. Konyagin, \emph{On a problem of Littlewood},
Math. USSR-Izv. \textbf{18} (1982), 205--225.

\bibitem{KN}
L. Kuipers and H. Niederreiter, \emph{Uniform Distribution of Sequences},
Wiley, New York, 1974.

\bibitem{lew}
M. Lewko, \emph{An improved upper bound for the sum-free subset constant},
J. Integer Seq. \textbf{13} (2010), Article 10.8.3, 15 pp.

\bibitem{mps}
O. C. McGehee, L. Pigno, and B. Smith,
\emph{Hardy's inequality and the $L^1$-norm of exponential sums},
Ann. of Math. (2) \textbf{113} (1981), 613--618.

\bibitem{mv}
H. L. Montgomery and R. C. Vaughan,
\emph{Multiplicative Number Theory I: Classical Theory},
Cambridge Studies in Advanced Mathematics \textbf{97},
Cambridge University Press, Cambridge, 2007.

\bibitem{mo}
S. A. Morris, \emph{Pontryagin Duality and the Structure of Locally
Compact Abelian Groups}, London Math. Soc. Lecture Note Ser. \textbf{29},
Cambridge University Press, 1977.

\bibitem{pick}
G. Pick, \emph{Geometrisches zur Zahlenlehre},
Lotos (Prag), N.F. \textbf{19} (1899), 311--319.

\bibitem{rud}
W. Rudin, \emph{Trigonometric series with gaps},
J. Math. Mech. \textbf{9} (1960), 203--227.

\bibitem{rag}
W. Rudin, \emph{Fourier Analysis on Groups},
Interscience Publishers, New York, 1962.

\bibitem{ra}
W. Rudin, \emph{Real and Complex Analysis}, 3rd ed.,
McGraw--Hill, New York, 1987.

\bibitem{san}
T. Sanders, \emph{The Littlewood--Gowers problem},
J. Anal. Math. \textbf{101} (2007), 123--162.

\bibitem{ST}
D. Saxton and A. Thomason,
\emph{Hypergraph containers},
Invent. Math. \textbf{201} (2015), 925--992.

\bibitem{sha}
G. Shakan, \emph{On the largest sum-free subset problem in the integers},
preprint, 2022, arXiv:2207.14210.

\bibitem{tv}
T. Tao and V. Vu, \emph{Additive Combinatorics},
Cambridge Studies in Advanced Mathematics \textbf{105},
Cambridge University Press, Cambridge, 2006.

\bibitem{zhang}
X. Zhang, \emph{A logarithmic saving in the sum-free subset problem},
preprint, 2026, arXiv:2611.31828.
\end{thebibliography}
\end{document}